\documentclass[11pt,a4paper]{article}
\usepackage[T1]{fontenc}
\usepackage{amsmath,amsfonts,amssymb,amsthm}
\usepackage{mathtools}
\usepackage{graphicx}
\usepackage{geometry}
\usepackage{algorithm,algpseudocode}
\usepackage{booktabs}
\usepackage{tabularx}
\usepackage{enumitem}
\usepackage{microtype}
\usepackage{xcolor}
\usepackage{float}
\theoremstyle{plain}
\newtheorem{theorem}{Theorem}[section]
\newtheorem{lemma}[theorem]{Lemma}
\newtheorem{proposition}[theorem]{Proposition}
\newtheorem{corollary}[theorem]{Corollary}
\theoremstyle{definition}
\newtheorem{definition}[theorem]{Definition}

\theoremstyle{remark}

\DeclareMathOperator{\dist}{dist}

\newcommand{\R}{\mathbb{R}}

\newcommand{\E}{\mathbb{E}}
\newcommand{\Dcal}{\mathcal{D}}
\newcommand{\Pcal}{P}
\newcommand{\SOL}{\operatorname{SOL}}
\DeclareMathOperator{\gap}{gap}
\DeclareMathOperator{\res}{res}
\DeclareMathOperator{\diam}{diam}
\DeclareMathOperator{\Zer}{Zer}

\newcommand{\Acal}{\mathcal{A}}
\newcommand{\figinclude}[2]{\includegraphics[#2]{#1}}

\usepackage[colorlinks=true,linkcolor=blue!50!black,citecolor=blue!50!black,urlcolor=blue!60!black,bookmarks=true,bookmarksnumbered=true,unicode=true]{hyperref}
\hypersetup{pdftitle={Minimax Round Complexity of Delayed First-Order Methods for Monotone Variational Inequalities},pdfauthor={Yair Censor and Yekini Shehu},pdfsubject={General adaptive oracle complexity with fixed-delay operator evaluations},pdfkeywords={variational inequalities, delayed oracle, minimax complexity, lower bounds, extragradient, composite-FEG}}

\title{{\bf Minimax Round Complexity of Delayed First-Order Methods for Monotone Variational Inequalities\par}}
\author{Yair Censor\thanks{\raggedright Department of Mathematics, University of Haifa, Mt.\ Carmel, Haifa 3498838, Israel; \protect\href{mailto:yair@math.haifa.ac.il}{\protect\nolinkurl{yair@math.haifa.ac.il}}.}
\and Yekini Shehu\thanks{\raggedright Corresponding author. School of Mathematical Sciences, Zhejiang Normal University, Jinhua 321004, China; \protect\href{mailto:yekini.shehu@zjnu.edu.cn}{\protect\nolinkurl{yekini.shehu@zjnu.edu.cn}}.}}
\date{December 4, 2026}

\begin{document}
\newcommand{\SlopeAffineGap}{-0.9978}
\newcommand{\SlopeAffineResidual}{-0.9976}
\newcommand{\SlopeGatedResidual}{-0.9991}
\newcommand{\MaxRoundedGapRatio}{0.08989}
\newcommand{\MaxRoundedResidualRatio}{0.09800}
\newcommand{\ScheduleExactMatchCount}{105}
\newcommand{\ScheduleComparisonCount}{105}

\maketitle

\begin{abstract}
\noindent
We determine the optimal asymptotic minimax round rates of smooth monotone variational inequalities when every first-order response is delayed by a fixed number \(\tau\) of rounds. The algorithm class allows arbitrary randomized adaptive transcript computation, at most one real query per round, idling, blind queries, and queries outside the feasible set. On a closed convex domain of Euclidean diameter \(D\), with an \(L\)-Lipschitz monotone operator, we prove that every \(N\)-round method satisfies
\[
\mathbb E[\operatorname{res}_C(\widehat x)]\ge \frac{\tau LD}{64(N+2\tau)},\qquad
\mathbb E[\operatorname{gap}_C(\widehat x)]\ge \frac{\tau LD^2}{4096(N+2\tau)}
\]
on an algorithm-independent high-dimensional distribution of instances. Spaced extragradient and composite-FEG give order-matching upper bounds, with exact finite-horizon query accounting. Hence the optimal asymptotic rates are \(\Theta(\tau LD^2/N)\) for the Minty gap and \(\Theta(\tau LD/N)\) for the normal-cone residual as \(N/\tau\to\infty\). A \(\tau\)-lane round-robin method attains the same explicit bounds without idling. The lower bound combines exactly flat gated operators with a new response-time depth coupling: a depth cap is governed by earliest possible response arrivals rather than by the number of issued queries. The argument requires no span, coordinate, or zero-respecting restriction. As implementation verification, round-by-round simulations on affine skew and nonlinear gated instances check the causal schedule accounting and illustrate the predicted inverse-iteration scaling on the tested runs; they are not used as independent evidence for the minimax lower bound.
\end{abstract}



\section{Introduction}\label{sec:intro}

Variational inequalities provide a common formulation for equilibrium problems, saddle-point computation, and monotone operator equations. First-order methods access these problems through evaluations of an operator \(F\), and their complexity is traditionally measured by the number of such evaluations. In many computational environments, however, an evaluation is not available when the next iterate must be formed. A simulation may require substantial processing time, a worker may communicate through a congested network, or several processes may share an oracle. The resulting restriction is informational: the algorithm must choose its next query from a transcript in which some earlier queries remain unanswered.

This paper studies the minimax consequences of that restriction for smooth monotone variational inequalities. We adopt a fixed-delay oracle model in which a query issued in round \(s\) returns its operator value at the beginning of round \(s+\tau\). At most one query is issued per round. The model permits idling, arbitrary computation on the received transcript, internal randomization, queries chosen without using any instance information, and queries outside the feasible set. The final output must be feasible. We ask how the accuracy achievable after \(N\) rounds depends on \(N\), the delay \(\tau\), the Lipschitz constant \(L\), and the domain diameter \(D\).

The two standard accuracy measures considered here serve different algorithmic purposes. The restricted Minty gap is the natural ergodic measure for extragradient and prox methods. The normal-cone residual measures the last-iterate stationarity of the inclusion \(0\in F(x)+N_C(x)\). A small residual implies a small Minty gap on a bounded domain, but the converse is not generally true. A complete delayed complexity theory should therefore settle both measures rather than infer one from the other.

\subsection{From delayed scheduling to optimal information complexity}\label{subsec:whynotscheduling}

A synchronous iteration requiring a fixed number of sequential operator responses can be lifted to the delayed model by waiting \(\tau\) rounds between successive queries. A two-response method such as extragradient then completes approximately \(N/(2\tau)\) iterations, and its synchronous guarantee gives a delayed rate of order \(\tau/N\). Running \(\tau\) independent copies in round-robin lanes keeps the oracle occupied while preserving the same virtual iteration count. Our upper-bound analysis develops these constructions with exact finite-horizon accounting.

Optimality requires an information-theoretic argument over the entire adaptive policy class. An unrestricted method may issue queries speculatively, use blind probes to seek hidden structure, pipeline several dependent computations, or combine partial responses in ways that differ from independent sequential trajectories. The lower bound proved here covers every such policy whose queries are measurable functions of the received transcript, without imposing a prescribed delayed recursion or a span model.

This minimax analysis complements recursion-specific stability theory. Step-size thresholds for delayed heavy ball or delayed extragradient momentum characterize particular scalar recursions, whereas our theorem determines the best worst-case accuracy achievable by arbitrary transcript computation. Together, these perspectives distinguish the stability of a fixed update rule from the information complexity of the delayed oracle itself.

\subsection{Main result}\label{subsec:mainintro}

Our main theorem determines both delayed minimax rates up to absolute constants. The upper bounds are explicit and deterministic; the lower bounds apply to every randomized adaptive algorithm in the fixed-delay class.

\begin{theorem}[headline result; proved in Sections~\ref{sec:upper} and~\ref{sec:coupling}]\label{thm:headline}
Let \(N,\tau\ge1\) and \(L,D>0\), and define
\[
n_N=\left\lfloor\frac{N-1}{2\tau}\right\rfloor.
\]
There are explicit delayed algorithms such that, for every globally defined monotone \(L\)-Lipschitz operator \(F:\R^d\to\R^d\) and every nonempty closed convex domain \(C\subseteq\R^d\) of diameter at most \(D\), whenever \(n_N\ge1\),
\begin{equation}\label{eq:headlineupper}
\gap_C(\bar z_{n_N})\le\frac{LD^2}{2n_N},
\qquad
\res_C(z_{n_N})\le\frac{2LD}{n_N}.
\end{equation}
Conversely, there are a finite dimension \(d\), a Euclidean ball \(C\subset\R^d\) of diameter \(D\), and an algorithm-independent distribution of monotone \(L\)-Lipschitz operators such that every randomized adaptive \(N\)-round algorithm satisfies
\begin{equation}\label{eq:headlinelower}
\E[\res_C(\widehat x)]\ge\frac{\tau LD}{64(N+2\tau)},
\qquad
\E[\gap_C(\widehat x)]\ge\frac{\tau LD^2}{4096(N+2\tau)}.
\end{equation}
Both expectations are over the random instance and the algorithm's independent random seed. Consequently, as \(N/\tau\to\infty\), the general adaptive minimax rates are
\[
\boxed{\ \Theta\!\left(\frac{\tau LD^2}{N}\right)\ \text{for Minty gap},
\qquad
\Theta\!\left(\frac{\tau LD}{N}\right)\ \text{for normal-cone residual}.\ }
\]
\end{theorem}

The lower-bound distribution is fixed before the algorithm is chosen. For each algorithm and each criterion separately, averaging over this distribution yields a fixed instance that attains the corresponding bound in expectation over the algorithm's seed. The dimension may grow polynomially with \(N\), up to a logarithmic factor, while the accuracy rates themselves contain no dimensional or logarithmic factor.

An equivalent accuracy formulation is informative. As the target accuracy tends to zero with the remaining parameters fixed, expected Minty-gap accuracy \(\varepsilon\) has worst-case round complexity \(\Theta(\tau LD^2/\varepsilon)\), and expected residual accuracy \(\varepsilon\) has complexity \(\Theta(\tau LD/\varepsilon)\). For arbitrary \(\varepsilon>0\), the corresponding minimax round complexities are more precisely \(\Theta(\tau+\tau LD^2/\varepsilon)\) and \(\Theta(\tau+\tau LD/\varepsilon)\), respectively. The additive \(\tau\) term is needed when \(\tau LD^2/\varepsilon\) or \(\tau LD/\varepsilon\) is comparable with or smaller than \(\tau\); it becomes asymptotically negligible as \(\varepsilon\to0\) with the remaining parameters fixed. In the small-accuracy regime, a fixed response lag therefore multiplies the optimal round complexity by \(\tau\), and neither blind querying nor unrestricted adaptive pipelining removes this multiplier.

\subsection{Contributions}\label{subsec:contributions}

The paper makes the following contributions.
\begin{enumerate}
\item \textbf{A general adaptive lower bound for delayed VIs.} We prove the two bounds in \eqref{eq:headlinelower} without imposing a Krylov, linear-span, coordinate, zero-respecting, or query-update restriction. The argument covers randomized algorithms, blind queries, and queries anywhere in the ambient space.
\item \textbf{Order-matching upper bounds from established base methods.} Direct scheduled lifts of extragradient and constrained composite-FEG give \(\gap_C\le LD^2/(2n_N)\) and \(\res_C\le2LD/n_N\), respectively. For each method, \(2n\) sequential responses suffice at round \(2n\tau+1\). The contribution here is exact delayed-horizon accounting, not a new synchronous convergence mechanism. Both estimates are proved in full, the composite-FEG specialization in Appendix~\ref{app:feg}.
\item \textbf{An optimal non-idling implementation.} A \(\tau\)-lane round-robin construction issues one real query in every round. Its most active lane completes exactly \(n_N\) two-response iterations, so it attains the same explicit bounds as the spaced schedules. Idling is therefore unnecessary for worst-case optimality.
\item \textbf{Response-time depth coupling under unrestricted probes.} The lower bound uses the existing exactly flat-gate idea in a different information model. Its new depth cap is controlled by earliest possible response arrivals through \(k_r=\max\{k_{r-1},k_{r-\tau}+1\}\), not by the number of issued queries. Radial projection makes the construction robust to unbounded probes, while one hidden coordinate supplies both a boundary-valid residual certificate and a Minty-gap certificate with a feasible dual witness. Section~\ref{subsec:related} gives a component-by-component comparison with the nondelayed higher-order construction of Zhang et al.~\cite{zhangetal2026}.
\item \textbf{Schedule-verification experiments.} We simulate both schedules on affine skew and nonlinear gated monotone operators as an implementation check. Exact error formulas on Euclidean balls avoid unverified numerical maximization. The experiments display the predicted \(n_N^{-1}\) scaling, satisfy every corresponding theoretical bound on the tested runs, and check exact agreement between spaced and non-idling lane outputs. They do not constitute independent evidence for the minimax lower bound.
\end{enumerate}

\subsection{Technical overview}\label{subsec:technicaloverview}

The lower-bound proof combines four components. First, \(F_V(x)=\lambda(x-T_V(x))\) uses a contraction built from a hidden orthonormal frame and exactly flat, globally \(1\)-Lipschitz scalar gates. This gives a globally Lipschitz, strongly monotone operator rather than an affine resisting-oracle instance. Second, radial projection before each gate controls arbitrary unbounded probes while preserving global regularity.

Third, a response-time depth cap governs the simulated operators:
\[
k_r=\max\{k_{r-1},k_{r-\tau}+1\},
\qquad
k_r\le1+\left\lfloor\frac{r-1}{\tau}\right\rfloor.
\]
The cap advances by at most one level per round, and a response can be simulated only after its \(\tau\)-round delay. On a constant-probability random-frame event, all omitted gates are exactly flat, so actual and simulated queries, responses, and outputs coincide exactly.

Fourth, one final coordinate remains hidden. A telescoping estimate gives a residual obstruction even on the boundary. For the Minty gap, a feasible witness varies only the last coordinate of the exact hidden zero and produces a quadratic dual value in the coordinate mismatch. The same event therefore serves both criteria.

\subsection{Related work}\label{subsec:related}

\paragraph{Monotone VIs and first-order rates.}
Information-based complexity originates with Nemirovski and Yudin~\cite{nemirovskyudin}. Extragradient and prox methods supply the classical \(O(1/n)\) weak-gap baseline~\cite{korpelevich,nemirovski2004}, with dual extrapolation and general VI theory providing further background~\cite{nesterov2007,facchineipang}. For standard extragradient and optimistic gradient descent--ascent, tight last-iterate guarantees and the separation between averaged and last-iterate behavior are established in~\cite{caioikonomouzheng2022,golowichetal2020}. For accelerated last-iterate residual accuracy, Halpern-type and anchored methods give near-optimal or optimal \(O(1/n)\) rates~\cite{diakonikolas2020,yoonryu}. The original FEG method is due to Lee and Kim~\cite{leekim2021}. We use constrained composite-FEG with \(A=N_C\), which yields \(2L\,\dist(z_0,\SOL(F,C))/n\) in the monotone case~\cite{caioikonomouzheng}; Appendix~\ref{app:feg} proves the required specialization. Our scheduling and lower-bound analysis lifts these synchronous evaluation guarantees into a tight complexity theory for delayed rounds.

\paragraph{Nondelayed lower bounds and adaptive constructions.}
Lower complexity bounds for bilinear saddle-point problems, including those of Ouyang and Xu~\cite{ouyangxu}, establish fundamental limits for important first-order algorithm classes. More recent higher-order VI lower bounds use exactly flat gates and random-frame transcript coupling to address arbitrary adaptive methods without span restrictions~\cite{zhangetal2026}. Our hard family is a first-order specialization of the flat-gated frame construction in~\cite[Section~10]{zhangetal2026}, modified by radial projection to admit arbitrary ambient-space probes. On top of that construction, we introduce a response-time information constraint for delayed first-order oracles: an algorithm may have many unanswered queries, but only returned responses can advance the simulated depth.

The component-by-component relationship is as follows.
\begin{itemize}
\item \textbf{Oracle and horizon.} Zhang et al. consider feasible queries returning complete higher-order jets under a nondelayed query budget. Here one operator value may be issued per round and returns after \(\tau\) rounds; complexity is measured by the \(N\)-round horizon.
\item \textbf{Information depth.} Their simulated depth follows the query index. Here \(k_r=\max\{k_{r-1},k_{r-\tau}+1\}\), so earliest possible response arrivals advance the simulated depth cap.
\item \textbf{Query locations.} Their random-frame argument uses feasible queries in the public domain. Here queries may lie anywhere in \(\R^d\), and radial projection controls gate inputs for unbounded probes.
\item \textbf{Accuracy certificates.} Their hidden coordinate gives a boundary-valid residual obstruction. Here one hidden-coordinate event also gives a restricted Minty-gap obstruction through a feasible output-dependent witness.
\item \textbf{Conclusion.} Their theorem determines nondelayed higher-order oracle exponents; ours determines optimal asymptotic delayed round rates and the multiplicative factor \(\tau\) for every randomized adaptive causal policy.
\end{itemize}

The delayed model requires a genuinely response-based depth analysis: before a response arrives, an algorithm may issue blind or speculative queries whose count exceeds the depth of the received transcript. The response-time recursion, its measurability argument, and the exact delayed-transcript coupling are therefore the central lower-bound steps here. Radial projection extends the construction to arbitrary ambient-space probes, and the feasible Minty witness adds a direct gap certificate to the residual obstruction. Together with the order-matching schedules and non-idling round-robin lanes, these elements determine the optimal delayed round rates for both accuracy criteria.

\paragraph{Delayed and asynchronous computation.}
Delayed and asynchronous models arise in distributed computation, stochastic optimization, online learning, and graph-oracle lower bounds~\cite{bertsekas,agarwal,joulani,woodworth2018}. Arjevani, Shamir, and Srebro prove tight delayed bounds in stochastic and quadratic settings, including a fixed-delay span model~\cite{arjevanidelayed}; DREAM studies non-idling delay-resistant momentum~\cite{dream}. For min--max problems, Adibi, Mitra, and Hassani analyze particular delayed recursions and an averaged duality gap~\cite{adibimitrahassani}. ADUCA uses full-cycle delayed updates in an adaptive cyclic block-coordinate VI method~\cite{aduca}. Theorem~\ref{thm:headline} advances this literature by determining optimal causal round complexity for the full randomized adaptive policy class under a fixed-delay first-order oracle, covering both the Minty gap and the normal-cone residual.

\subsection{Model scope and organization}\label{subsec:organization}

The theorem addresses general monotone Lipschitz operators on high-dimensional Euclidean balls under a deterministic common response lag and exact operator evaluations. The hard family consists of globally defined, strongly monotone gated operators, while the upper bounds apply to general constrained monotone VIs. This model isolates the effect of response time on optimal adaptive round complexity and covers blind queries, arbitrary ambient-space probes, idling, and non-idling policies.

Section~\ref{sec:prelim} defines all problem and oracle notation. Section~\ref{sec:mainresults} collects the minimax and accuracy-complexity statements. Sections~\ref{sec:upper} and~\ref{sec:nonidling} give the optimal algorithms and schedules. Sections~\ref{sec:hardfamily}--\ref{sec:coupling} contain the complete lower-bound proof. Section~\ref{sec:numerical} reports the numerical experiments, and Section~\ref{sec:discussion} discusses the algorithmic consequences and verification package. Appendices~\ref{app:feg} and~\ref{app:concentration} prove the composite-FEG specialization and the spherical concentration estimate used in the coupling argument.
\section{Preliminaries and the delayed oracle model}\label{sec:prelim}

\subsection{Monotone variational inequalities}

Throughout, \(\R^d\) is equipped with the Euclidean inner product \(\langle x,y\rangle=x^\top y\) and norm \(\|x\|=\sqrt{\langle x,x\rangle}\). The closed Euclidean ball of radius \(R\) centered at zero is \(B_2^d(R)\). The Euclidean diameter of a set \(C\) is
\[
\diam(C)=\sup_{x,y\in C}\|x-y\|.
\]
For a nonempty closed convex set \(C\subseteq\R^d\), the Euclidean projection \(P_C(x)\) is the unique minimizer of \(\|z-x\|\) over \(z\in C\). It is characterized by
\begin{equation}\label{eq:projectioncharacterization}
z=P_C(x)
\quad\Longleftrightarrow\quad
z\in C\ \text{and}\ \langle z-x,y-z\rangle\ge0\ \ \forall y\in C.
\end{equation}
The normal cone of \(C\) at \(x\in C\) is
\[
N_C(x)=\{v\in\R^d:\langle v,y-x\rangle\le0\ \text{for all }y\in C\}.
\]
For a ball and \(\|x\|=R\), this cone is \(\{\alpha x:\alpha\ge0\}\); it is \(\{0\}\) at interior points.

An operator \(F:\R^d\to\R^d\) is \emph{monotone} if
\[
\langle F(x)-F(y),x-y\rangle\ge0\qquad\forall x,y,
\]
\(\mu\)-\emph{strongly monotone} if the same inner product is at least \(\mu\|x-y\|^2\), and \(L\)-\emph{Lipschitz} if
\[
\|F(x)-F(y)\|\le L\|x-y\|\qquad\forall x,y.
\]
The associated Stampacchia variational inequality is to find \(x\in C\) such that
\begin{equation}\label{eq:stampacchia}
\langle F(x),y-x\rangle\ge0\qquad\forall y\in C.
\end{equation}
Equivalently, \(0\in F(x)+N_C(x)\). We denote the solution set by
\[
\SOL(F,C)=\Zer(F+N_C)=\{x\in C:0\in F(x)+N_C(x)\}.
\]
For a continuous monotone operator on a nonempty compact convex set, this set is nonempty; see, for example, Facchinei and Pang~\cite{facchineipang}. In particular, \(\SOL(F,C)\neq\varnothing\) whenever \(C\) has finite diameter.

\subsection{Accuracy criteria}

For a feasible candidate \(x\in C\), define the restricted Minty gap and normal-cone residual by
\begin{equation}\label{eq:accuracydefinitions}
\gap_C(x)=\sup_{y\in C}\langle F(y),x-y\rangle,
\qquad
\res_C(x)=\dist(-F(x),N_C(x))
=\inf_{v\in N_C(x)}\|F(x)+v\|.
\end{equation}
Both quantities are nonnegative on the problem class considered here. The residual is zero exactly at a solution of \eqref{eq:stampacchia}. The Minty gap uses \(F(y)\), rather than \(F(x)\), in the supremum; this distinction is important for the lower-bound certificate.

The two criteria satisfy the following one-way comparison.

\begin{lemma}[residual controls Minty gap]\label{lem:resgap}
If \(\diam(C)\le D\) and \(F\) is monotone, then
\[
\gap_C(x)\le D\,\res_C(x)\qquad\forall x\in C.
\]
\end{lemma}

\begin{proof}
Choose \(v\in N_C(x)\) with \(\|F(x)+v\|=\res_C(x)\); the infimum is attained because \(N_C(x)\) is nonempty, closed, and convex, and \(v\mapsto\|F(x)+v\|\) is continuous and coercive. Monotonicity and the normal-cone inequality give
\begin{align*}
\langle F(y),x-y\rangle
&\le\langle F(x),x-y\rangle\\
&=\langle F(x)+v,x-y\rangle+\langle v,y-x\rangle\\
&\le\res_C(x)\|x-y\|
\le D\,\res_C(x).
\end{align*}
Take the supremum over \(y\in C\).
\end{proof}

The reverse implication is false in general. For example, on \(C=[0,1]\) with \(F(y)=y\), every \(x\in(0,1)\) satisfies \(\gap_C(x)=x^2/4\) and \(\res_C(x)=x\), so \(\gap_C(x)/\res_C(x)\to0\) as \(x\downarrow0\). Thus an ergodic Minty-gap guarantee does not by itself provide the optimal last-iterate residual rate. This is why the upper and lower bounds below are proved separately.

\subsection{Fixed-delay first-order information}\label{subsec:oracle}

Let \(\tau\ge1\) be an integer response lag and let \(N\ge1\) be the round horizon. An algorithm may issue at most one real operator query in each round. If it issues \(q_s\in\R^d\) in round \(s\), the response \(F(q_s)\) becomes available at the beginning of round \(s+\tau\). Computation, memory, and projection operations are not charged; only the round schedule and oracle information constrain the algorithm.

For each run, let \(\mathcal I\subseteq\{1,\ldots,N\}\) be the set of rounds in which a real query is issued. The decision to query or idle at round \(r\), and the query point when \(r\in\mathcal I\), are arbitrary measurable functions of the internal random seed \(\xi\) and the received history. The seed is independent of the problem instance. The received history is
\begin{equation}\label{eq:history}
H_r=\{(s,q_s,F(q_s)):s\in\mathcal I,\ s\le r-\tau\}.
\end{equation}
Thus idle rounds produce no oracle response and no entry in the history. For notational convenience only, we may pad idle rounds with dummy query indices; these indices are ignored and never supply operator values. For definiteness, if round \(r\) is idle, set \(q_r=0\) solely for notational purposes; this padded point is not queried and supplies no oracle response or history entry. The final output \(\widehat x\in C\) is an arbitrary measurable function of \(\xi\) and \(H_N\). No restriction is placed on the coordinates, norm, or span of a real query \(q_r\), and no algebraic restriction is placed on transcript computation.

\begin{definition}[general adaptive fixed-delay class]\label{def:delayclass}
At a fixed horizon \(N\), the class \(\Dcal_\tau\) consists of all randomized algorithms satisfying the preceding causality, query-rate, and feasibility requirements; the fixed horizon is suppressed from the notation. A \emph{blind query} is a real query chosen without using any instance-dependent response. An \emph{outside-domain query} is a real query \(q_r\notin C\). Both are allowed in \(\Dcal_\tau\).
\end{definition}

A response arriving at the beginning of round \(r\) may be used to choose a real query \(q_r\). Even when \(\tau=1\), a query cannot depend on its own response. At the same horizon \(N\), if \(\tau'\ge\tau\), every policy in \(\Dcal_{\tau'}\) can be implemented under lag \(\tau\) by restricting its query and output rules to the subhistory available under lag \(\tau'\). Hence \(\Dcal_{\tau'}\subseteq\Dcal_\tau\). This inclusion compares causal policy classes through their input restrictions; their endogenously generated histories may differ along a run.

For lower bounds, the instance distribution and all its parameters may depend on \(N,\tau,L,D\), but not on the algorithm or its seed. For upper bounds, the delayed algorithms are deterministic once the initial point is fixed. We distinguish throughout between \emph{issued queries}, \emph{received responses}, and \emph{completed sequential iterations}; these counts differ by explicit boundary terms.
\section{Minimax round complexity and its consequences}\label{sec:mainresults}

Theorem~\ref{thm:headline} combines three statements proved separately below: a delayed extragradient upper bound (Theorem~\ref{thm:delayedeg}), a delayed composite-FEG upper bound (Theorem~\ref{thm:delayedfeg}), and a general adaptive lower bound (Theorem~\ref{thm:mainlower}). Table~\ref{tab:mainrates} summarizes the resulting horizon accounting.

\begin{table}[htbp]
\centering
\caption{Optimal delayed accuracy after \(N\) rounds. Here \(n_N=\lfloor(N-1)/(2\tau)\rfloor\), and the upper bounds require \(n_N\ge1\). The lower-bound expectations combine instance and algorithm randomness.}
\label{tab:mainrates}
\small
\begin{tabular}{@{}>{\raggedright\arraybackslash}p{0.19\textwidth}>{\raggedright\arraybackslash}p{0.24\textwidth}>{\raggedright\arraybackslash}p{0.22\textwidth}>{\raggedright\arraybackslash}p{0.25\textwidth}@{}}
\toprule
Criterion & Optimal delayed method & Explicit upper bound & General adaptive lower bound\\
\midrule
Minty gap & Spaced or non-idling extragradient; ergodic output & \(\displaystyle \gap_C\le\frac{LD^2}{2n_N}\) & \(\displaystyle \E[\gap_C]\ge\frac{\tau LD^2}{4096(N+2\tau)}\)\\
\addlinespace[0.5em]
Normal-cone residual & Spaced or non-idling composite-FEG; last-iterate output & \(\displaystyle \res_C\le\frac{2LD}{n_N}\) & \(\displaystyle \E[\res_C]\ge\frac{\tau LD}{64(N+2\tau)}\)\\
\bottomrule
\end{tabular}
\end{table}

For either criterion, \(n_N=\Theta(N/\tau)\) as \(N/\tau\to\infty\), so the upper and lower bounds have the same order in every parameter \(N,\tau,L,D\). Explicit two-query base methods attain the optimal rates, while the lower bound covers the entire general adaptive class.

\subsection{Accuracy-to-round conversion}

\begin{corollary}[optimal accuracy complexity in rounds]\label{cor:epsilon}
Let \(\varepsilon>0\). To guarantee expected Minty-gap accuracy at most \(\varepsilon\) for every instance, every general adaptive method requires, in the worst case,
\[
N\ge\frac{\tau LD^2}{4096\varepsilon}-2\tau,
\]
whereas for delayed extragradient the required horizon is at most
\[
2\tau\left\lceil\frac{LD^2}{2\varepsilon}\right\rceil+1;
\]
in particular, it suffices to take \(N\) equal to this quantity.
To guarantee expected normal-cone residual accuracy at most \(\varepsilon\), every general adaptive method requires
\[
N\ge\frac{\tau LD}{64\varepsilon}-2\tau,
\]
whereas for delayed composite-FEG the required horizon is at most
\[
2\tau\left\lceil\frac{2LD}{\varepsilon}\right\rceil+1;
\]
in particular, it suffices to take \(N\) equal to this quantity.
Consequently, for every \(\varepsilon>0\), the minimax round complexities are
\[
\Theta\!\left(\tau+\frac{\tau LD^2}{\varepsilon}\right)
\quad\text{and}\quad
\Theta\!\left(\tau+\frac{\tau LD}{\varepsilon}\right),
\]
respectively. Hence, as \(\varepsilon\to0\) with \(\tau,L,D\) fixed, they simplify to \(\Theta(\tau LD^2/\varepsilon)\) and \(\Theta(\tau LD/\varepsilon)\).
\end{corollary}

\begin{proof}
For necessity, an algorithm guaranteeing expected error at most \(\varepsilon\) on every fixed instance must also guarantee it under the algorithm-independent instance distribution of Theorem~\ref{thm:mainlower}. Rearranging \eqref{eq:headlinelower} gives the stated inequalities. For sufficiency, choose the smallest \(n\) for which the appropriate bound in \eqref{eq:headlineupper} is at most \(\varepsilon\). Both schedules complete \(n\) iterations by round \(2n\tau+1\), and the ceiling estimates give \(N=O(\tau+\tau LD^2/\varepsilon)\) or \(N=O(\tau+\tau LD/\varepsilon)\), respectively.

It remains to justify the additive delay term in the lower bound. If \(N\le\tau\), no operator response is received, so the output law is independent of the instance. On a ball \(C\) of radius \(R=D/2\), consider the two constant operators \(F_\pm(x)=\pm Au\), where \(\|u\|=1\) and \(A>0\). Both are monotone and \(L\)-Lipschitz, and their respective VI solutions are \(\mp Ru\). Writing \(g_\pm\) and \(r_\pm\) for their gap and residual at an arbitrary \(x\in C\), direct evaluation gives
\[
g_+(x)+g_-(x)=2AR,
\qquad
\max\{r_+(x),r_-(x)\}\ge A.
\]
The residual inequality is immediate in the interior; on the boundary, choose the sign for which the constant operator has nonnegative inner product with \(x\). Averaging over the two instances and the algorithm's seed and letting \(A\to\infty\) shows that no finite worst-case expected error can be guaranteed when \(N\le\tau\). Thus \(N\ge\tau+1\). Combining this with the two displayed rearranged lower bounds, separately according to whether the accuracy scale is comparable to or larger than \(\tau\), yields the asserted \(\Theta(\tau+\tau LD^2/\varepsilon)\) and \(\Theta(\tau+\tau LD/\varepsilon)\) complexities.
\end{proof}

\subsection{Quantifiers and scope of the minimax statement}

The minimax lower bound is a statement about an algorithm-independent \emph{distribution} of instances. Formally, for fixed \(N,\tau,L,D\), we construct a finite dimension and a random frame \(V\), after which every algorithm \(\Acal\) satisfies
\[
\E_{V,\xi}[\operatorname{error}(\Acal;F_V)]
\ge c_{\operatorname{error}}\frac{\tau\,\operatorname{scale}}{N+2\tau},
\]
with the constants and scales from \eqref{eq:headlinelower}. This displayed order of quantifiers expresses the distributional minimax guarantee. For each \(\Acal\) and criterion, averaging over \(V\) yields a fixed \(V\) for which \(\E_\xi\) satisfies the corresponding lower bound.

The lower-bound family is high-dimensional. Its dimension is polynomial in the horizon parameters up to a logarithmic factor and is specified explicitly in \eqref{eq:dimension}. The resulting worst-case information-complexity theorem applies to Euclidean domains with a fixed deterministic delay and exact operator values, and its accuracy rates are independent of dimension and logarithmic factors.
\section{Optimal delayed upper bounds}\label{sec:upper}

\subsection{Exact emulation and response accounting}

We do not develop a new synchronous base method in this section. We isolate the direct causal scheduling argument that lifts an established synchronous method whose next query depends only on earlier responses, with exact finite-horizon accounting.

\begin{proposition}[spaced emulation]\label{prop:emulation}
Let a synchronous method issue its \(j\)-th query only after receiving the response to query \(j-1\). Then the delayed schedule
\[
r_j=(j-1)\tau+1
\]
belongs to \(\Dcal_\tau\). If the synchronous method is run without early termination, by round \(N\), exactly
\begin{equation}\label{eq:mN}
m_N=1+\left\lfloor\frac{N-1}{\tau}\right\rfloor
\end{equation}
queries have been issued. If the synchronous output associated with query \(j\) depends only on its first \(j-1\) responses, that output is available at round \(r_j\). If an iteration requires \(p\) sequential responses, \(n\) complete iterations use \(pn\) queries and finish by round \(pn\tau+1\).
\end{proposition}

\begin{proof}
The response to query \(j-1\), issued at \(r_{j-1}\), arrives at \(r_{j-1}+\tau=r_j\). Induction therefore shows that every delayed query and response coincides with the synchronous transcript on the same instance and seed. The condition \(r_j\le N\) is equivalent to \(j\le1+(N-1)/\tau\), proving \eqref{eq:mN}. For a \(p\)-response iteration, the final response of iteration \(j\) arrives at round \((pj)\tau+1\).
\end{proof}

The \(+1\) in \eqref{eq:mN} counts the initial query, which needs no earlier response. An output indexed by completed responses has count \(m_N-1\), not \(m_N\). We use completed two-response iterations below, so the relevant count is \(n_N=\lfloor(N-1)/(2\tau)\rfloor\).

\subsection{Delayed extragradient for the Minty gap}

Starting from \(x_0\in C\), one synchronous extragradient iteration is
\begin{equation}\label{eq:eg}
z_j=P_C(x_j-\eta F(x_j)),\qquad
x_{j+1}=P_C(x_j-\eta F(z_j)).
\end{equation}
After \(n\) iterations, the ergodic output is \(\bar z_n=n^{-1}\sum_{j=0}^{n-1}z_j\). Both queries are sequential: \(z_j\) depends on \(F(x_j)\), and \(x_{j+1}\) depends on \(F(z_j)\).

\begin{algorithm}[htbp]
\caption{Spaced two-response delayed method}
\label{alg:spaced}
\begin{algorithmic}[1]
\Require Initial state, delay \(\tau\), iteration number \(n\)
\For{\(j=0,\ldots,n-1\)}
\State Issue the iteration's first query at round \(2j\tau+1\).
\State Receive its response at the beginning of round \((2j+1)\tau+1\); compute the second query point and issue the second query in that round.
\State Receive the second response at the beginning of round \(2(j+1)\tau+1\); complete iteration \(j\) and form the next state.
\EndFor
\State Return the base method's output at round \(2n\tau+1\).
\end{algorithmic}
\end{algorithm}

\begin{lemma}[synchronous extragradient estimate]\label{lem:egbase}
If \(n\ge1\), \(F\) is monotone and \(L\)-Lipschitz, \(\diam(C)\le D\), and \(0<\eta\le1/L\), then
\[
\gap_C(\bar z_n)\le\frac{D^2}{2\eta n}.
\]
In particular, \(\eta=1/L\) gives \(\gap_C(\bar z_n)\le LD^2/(2n)\).
\end{lemma}

\begin{proof}
Fix \(y\in C\). Applying \eqref{eq:projectioncharacterization} to the two projections in \eqref{eq:eg}, with the test points \(x_{j+1}\) and \(y\), respectively, gives
\begin{align*}
\eta\langle F(x_j),z_j-x_{j+1}\rangle
&\le\langle z_j-x_j,x_{j+1}-z_j\rangle,\\
\eta\langle F(z_j),x_{j+1}-y\rangle
&\le\langle x_{j+1}-x_j,y-x_{j+1}\rangle.
\end{align*}
We use the decomposition
\[
\langle F(z_j),z_j-y\rangle
=\langle F(z_j),z_j-x_{j+1}\rangle
+\langle F(z_j),x_{j+1}-y\rangle.
\]
Adding the two projection inequalities yields
\begin{align*}
\eta\langle F(z_j),z_j-y\rangle
&\le \eta\langle F(z_j)-F(x_j),z_j-x_{j+1}\rangle
+\langle z_j-x_j,x_{j+1}-z_j\rangle\\
&\quad+\langle x_{j+1}-x_j,y-x_{j+1}\rangle.
\end{align*}
The Lipschitz estimate and \(2ab\le a^2+b^2\) imply
\[
\eta\langle F(z_j)-F(x_j),z_j-x_{j+1}\rangle
\le\frac{\eta L}{2}\bigl(\|z_j-x_j\|^2+\|z_j-x_{j+1}\|^2\bigr).
\]
The two remaining inner products have the algebraic identity
\begin{align*}
&2\langle z_j-x_j,x_{j+1}-z_j\rangle
+2\langle x_{j+1}-x_j,y-x_{j+1}\rangle\\
&\quad=\|x_j-y\|^2-\|x_{j+1}-y\|^2
-\|x_j-z_j\|^2-\|z_j-x_{j+1}\|^2.
\end{align*}
Since \(\eta L\le1\), the negative quadratic terms cancel, leaving
\[
\langle F(z_j),z_j-y\rangle
\le\frac1{2\eta}\bigl(\|x_j-y\|^2-\|x_{j+1}-y\|^2\bigr).
\]
Monotonicity gives \(\langle F(y),z_j-y\rangle\le\langle F(z_j),z_j-y\rangle\). Summing over \(j=0,\ldots,n-1\) and using \(\|x_0-y\|\le D\) proves the claim.
\end{proof}

\begin{theorem}[delayed extragradient upper bound]\label{thm:delayedeg}
Run \eqref{eq:eg} with \(\eta=1/L\) under Algorithm~\ref{alg:spaced}. Then \(2n\) sequential queries produce \(\bar z_n\) at round \(2n\tau+1\). At an arbitrary round \(N\) with \(n_N=\lfloor(N-1)/(2\tau)\rfloor\ge1\),
\begin{equation}\label{eq:delayedeg}
\gap_C(\bar z_{n_N})\le\frac{LD^2}{2n_N}
=\Theta\!\left(\frac{\tau LD^2}{N}\right)
\quad(N/\tau\to\infty).
\end{equation}
\end{theorem}

\begin{proof}
The first response arrives exactly when \(z_j\) must be computed, and the second arrives exactly when \(x_{j+1}\) and the next query must be formed. Thus Algorithm~\ref{alg:spaced} reproduces the synchronous transcript. Lemma~\ref{lem:egbase} supplies the inequality, and \(n_N=\Theta(N/\tau)\) supplies the asymptotic form.
\end{proof}

\subsection{Delayed composite-FEG for the normal-cone residual}

For a last-iterate residual guarantee, we use constrained composite-FEG. Starting with \(z_0\in C\) and \(c_0=0\), set \(\beta_k=1/(k+1)\) and \(\eta=1/L\). For \(k\ge0\), define
\begin{align}
z_{k+1/2}
&=\beta_kz_0+(1-\beta_k)z_k
-(1-\beta_k)\eta(F(z_k)+c_k),\label{eq:fega}\\
z_{k+1}
&=P_C\!\left[\beta_kz_0+(1-\beta_k)z_k-\eta F(z_{k+1/2})\right],\label{eq:fegb}\\
c_{k+1}
&=\frac{\beta_kz_0+(1-\beta_k)z_k-\eta F(z_{k+1/2})-z_{k+1}}{\eta}.\label{eq:fegc}
\end{align}
By \eqref{eq:projectioncharacterization}, \(c_{k+1}\in N_C(z_{k+1})\). Each iteration uses two sequential \(F\)-queries. The half iterate \(z_{k+1/2}\) need not belong to \(C\); this is permitted by Definition~\ref{def:delayclass}. FEG originates with Lee and Kim~\cite{leekim2021}, and the general constrained comonotone composite-FEG method appears in Cai, Oikonomou, and Zheng~\cite{caioikonomouzheng}; Appendix~\ref{app:feg} gives a self-contained proof of the monotone specialization used here.

\begin{algorithm}[htbp]
\caption{Delayed composite-FEG iteration}
\label{alg:feg}
\begin{algorithmic}[1]
\Require \(z_0\in C\), \(c_0=0\), \(\eta=1/L\), delay \(\tau\), iteration number \(n\)
\For{\(k=0,\ldots,n-1\)}
\State At round \(2k\tau+1\), query \(F(z_k)\).
\State At round \((2k+1)\tau+1\), receive \(F(z_k)\), compute \(z_{k+1/2}\) by \eqref{eq:fega}, and query \(F(z_{k+1/2})\).
\State At round \(2(k+1)\tau+1\), receive \(F(z_{k+1/2})\), and compute \(z_{k+1}\) and \(c_{k+1}\) by \eqref{eq:fegb}--\eqref{eq:fegc}.
\EndFor
\State Return \(z_n\).
\end{algorithmic}
\end{algorithm}

\begin{theorem}[delayed composite-FEG upper bound]\label{thm:delayedfeg}
Algorithm~\ref{alg:feg} uses \(2n\) sequential queries and produces \(z_n\) at round \(2n\tau+1\). At round \(N\), with \(n_N=\lfloor(N-1)/(2\tau)\rfloor\ge1\),
\begin{equation}\label{eq:delayedfeg}
\res_C(z_{n_N})
\le\frac{2L\,\dist(z_0,\SOL(F,C))}{n_N}
\le\frac{2LD}{n_N}
=\Theta\!\left(\frac{\tau LD}{N}\right)
\quad(N/\tau\to\infty).
\end{equation}
\end{theorem}

\begin{proof}
The query schedule is causal for the same reason as in Theorem~\ref{thm:delayedeg}. For the synchronous estimate, set \(A=N_C\), \(a_k=\eta(F(z_k)+c_k)\), and
\[
U_k=\frac{k^2}{2}\|a_k\|^2+k\langle a_k,z_k-z_0\rangle,\qquad k\ge1.
\]
Theorem~\ref{thm:fegbase} in Appendix~\ref{app:feg} proves \(U_1\le0\), \(U_{k+1}\le U_k\), and
\[
\frac{\eta^2n^2}{4}\res_C(z_n)^2-\dist(z_0,\SOL(F,C))^2\le U_n.
\]
Consequently, \(\res_C(z_n)\le2D/(\eta n)\). With \(\eta=1/L\), this is \eqref{eq:delayedfeg}.
\end{proof}

Theorems~\ref{thm:delayedeg} and~\ref{thm:delayedfeg} prove the upper half of Theorem~\ref{thm:headline}. They apply to every instance in the class covered by the lower bound and use no instance-specific scheduling information beyond \(L\) and \(\tau\).
\section{Non-idling optimal schedules}\label{sec:nonidling}

Algorithm~\ref{alg:spaced} leaves rounds unused between dependent queries. This section eliminates those idle rounds while preserving the same optimal accuracy bounds and explicit constants. The construction uses informationally separate lanes, with no probabilistic independence assumption, and attains the minimax rate with one real query in every round.

Partition the rounds into \(\tau\) lanes. Lane \(\ell\in\{1,\ldots,\tau\}\) is active precisely in rounds
\[
\ell,\ \ell+\tau,\ \ell+2\tau,\ldots.
\]
Each lane runs a separate copy of the chosen sequential base method. When a lane is active, it issues that copy's next query. A query returns at the beginning of the next active round of the same lane, exactly when the copy needs its response. Transcripts are not mixed between lanes. If a copy terminates before round \(N\), its lane issues duplicate queries whose responses are ignored.

\begin{algorithm}[htbp]
\caption{Non-idling \(\tau\)-lane round robin}
\label{alg:roundrobin}
\begin{algorithmic}[1]
\Require Delay \(\tau\), horizon \(N\), separate copies of a sequential base method
\For{\(r=1,\ldots,N\)}
\State Set \(\ell=1+((r-1)\bmod\tau)\).
\State Process any response arriving for lane \(\ell\) and update only that lane's state.
\State Issue lane \(\ell\)'s next sequential query; if its copy has terminated, issue a duplicate query and ignore its response.
\EndFor
\State Return the output of a lane with the largest number of completed iterations.
\end{algorithmic}
\end{algorithm}

\begin{corollary}[non-idling optimal method]\label{cor:nonidling}
Algorithm~\ref{alg:roundrobin}, instantiated with extragradient or composite-FEG, belongs to \(\Dcal_\tau\), issues exactly one real query in every round, and attains \eqref{eq:delayedeg} and \eqref{eq:delayedfeg}. More precisely, lane \(1\) issues
\begin{equation}\label{eq:lanequeries}
Q_N=1+\left\lfloor\frac{N-1}{\tau}\right\rfloor
\end{equation}
queries and has \(Q_N-1\) responses available by round \(N\). For either two-response base method, it completes
\begin{equation}\label{eq:laneiterations}
\left\lfloor\frac{Q_N-1}{2}\right\rfloor
=\left\lfloor\frac{N-1}{2\tau}\right\rfloor=n_N
\end{equation}
iterations. Its output therefore satisfies, whenever \(n_N\ge1\),
\[
\gap_C(\bar z_{n_N})\le\frac{LD^2}{2n_N}
\quad\text{or}\qquad
\res_C(z_{n_N})\le\frac{2LD}{n_N},
\]
respectively.
\end{corollary}

\begin{proof}
Lane \(1\) is active in rounds \(1+a\tau\), and \(1+a\tau\le N\) exactly when \(a\le(N-1)/\tau\), proving \eqref{eq:lanequeries}. Every query except possibly the last has its next active round within the horizon, so \(Q_N-1\) responses are available. Response alignment makes each lane an exact synchronous run of its base method. The floor identity follows from
\[
\left\lfloor\frac{\lfloor a/\tau\rfloor}{2}\right\rfloor
=\left\lfloor\frac{a}{2\tau}\right\rfloor,
\qquad a\in\mathbb Z_{\ge0}.
\]
The two base guarantees then apply with unchanged constants.
\end{proof}

For comparison, a spaced two-response schedule uses \(2n_N\) real queries by round \(N\), whereas Algorithm~\ref{alg:roundrobin} uses \(N\). The matching lower bound in Theorem~\ref{thm:mainlower} certifies that this full oracle utilization preserves the optimal worst-case accuracy order. In the numerical experiments, the first round-robin lane follows exactly the same query and update sequence as the spaced method.
\section{The hard family: globally regular flat-gated operators}\label{sec:hardfamily}

We now construct the instances used in the lower bound. Our hard family is the first-order specialization of the flat-gated frame construction of Zhang et al.~\cite[Section~10]{zhangetal2026}, modified by applying radial projection before every gate so that arbitrary ambient-space queries are admitted. A raw affine skew operator is insufficient for arbitrary adaptive algorithms: blind queries along a basis can identify an affine operator, after which its zero can be computed without following the intended information chain. Exactly flat nonlinear gates prevent this direct identification. Every operator in the family is globally monotone and Lipschitz.

\subsection{An exactly flat scalar gate}

For \(\kappa>0\), define the even derivative profile \(\rho\) and the odd gate \(h_\kappa\) by
\begin{equation}\label{eq:gate}
\rho(u)=
\begin{cases}
0,&|u|\le1/2,\\[0.2em]
(4u^2-1)/3,&1/2<|u|<1,\\[0.2em]
1,&|u|\ge1,
\end{cases}
\qquad
h_\kappa(s)=\kappa\int_0^{s/\kappa}\rho(u)\,du.
\end{equation}
Here \(\rho\) is the derivative profile, not an operator or a probability. Direct integration gives, for nonnegative \(s\),
\begin{equation}\label{eq:gateexplicit}
h_\kappa(s)=
\begin{cases}
0,&0\le s\le\kappa/2,\\[0.2em]
\kappa\bigl(4(s/\kappa)^3/9-(s/\kappa)/3+1/9\bigr),
&\kappa/2<s\le\kappa,\\[0.2em]
s-7\kappa/9,&s\ge\kappa.
\end{cases}
\end{equation}
The odd extension determines negative arguments.

\begin{lemma}[gate properties]\label{lem:gate}
The function \(h_\kappa\) is odd and continuously differentiable, and it satisfies
\begin{equation}\label{eq:gateproperties}
0\le h_\kappa'\le1,\qquad
|h_\kappa(s)-h_\kappa(t)|\le|s-t|,\qquad
h_\kappa(s)\ge s-\kappa\quad(s\ge0),
\end{equation}
together with the exact flatness property
\begin{equation}\label{eq:flat}
h_\kappa(s)=0\qquad\text{whenever }|s|\le\kappa/2.
\end{equation}
Moreover, \(0\le h_\kappa(s)\le s\) for \(s\ge0\).
\end{lemma}

\begin{proof}
Since \(\rho\) is even and the integral is taken from zero, \(h_\kappa\) is odd. The fundamental theorem of calculus gives \(h_\kappa'(s)=\rho(s/\kappa)\), and \(0\le\rho\le1\) by \eqref{eq:gate}. The Lipschitz estimate follows from this derivative bound. For \(s\ge\kappa\), \eqref{eq:gateexplicit} gives \(h_\kappa(s)=s-7\kappa/9\ge s-\kappa\); on \(0\le s\le\kappa\), direct inspection of the other two branches gives the same inequality. Alternatively, \(s-h_\kappa(s)=\kappa\int_0^{s/\kappa}(1-\rho(u))\,du\), whose value is nonnegative and at most \(\kappa\). Exact flatness and \(h_\kappa(s)\le s\) are immediate from \eqref{eq:gateexplicit}.
\end{proof}

Only Lemma~\ref{lem:gate} is used in the lower-bound proof. In particular, the fixed-point and certificate arguments use the oddness and sign properties of \(h_\kappa\), the bounds \(h_\kappa(s)\ge s-\kappa\) and \(0\le h_\kappa(s)\le s\) for \(s\ge0\), and the exact flatness \eqref{eq:flat}.

\subsection{Frame, radial projection, and operator}

Let \(V=(v_1,\ldots,v_m)\) be an orthonormal frame in \(\R^d\), meaning that \(v_i^\top v_j=1\) if \(i=j\) and zero otherwise. Let \(C=B_2^d(R)\), so \(D=2R\), and let \(\Pcal_R=P_C\). Define
\begin{align}
q&=1-\frac1{2m},\qquad c=\frac{R}{2\sqrt m},\qquad
\kappa=\frac{c}{8m}=\frac{R}{16m^{3/2}},\qquad \lambda=\frac L2,
\label{eq:parameters}\\
T_V(x)&=cv_1+q\sum_{i=1}^{m-1}
 h_\kappa(\langle v_i,\Pcal_Rx\rangle)v_{i+1},
\qquad F_V(x)=\lambda\bigl(x-T_V(x)\bigr).
\label{eq:operator}
\end{align}
The template, horizon parameters, and constants may be public; only the frame \(V\) is hidden. The projection \(\Pcal_R\) is applied before every gate. Hence \(\|\Pcal_Rx\|\le R\) even when an algorithm probes arbitrarily far outside \(C\). Lemma~\ref{lem:regularity} adapts the regularity and exact-zero argument of~\cite[Lemma~10.2]{zhangetal2026} to this projected first-order setting.

\begin{lemma}[global regularity and exact solution]\label{lem:regularity}
For every orthonormal frame \(V\), the following statements hold.
\begin{enumerate}
\item \(T_V\) is globally \(q\)-contractive and maps \(C\) into itself.
\item \(F_V\) is globally \(L\)-Lipschitz and \(\lambda(1-q)\)-strongly monotone.
\item The unique zero \(x^\star\) of \(F_V\) lies in \(C\). Its frame coordinates are
\begin{equation}\label{eq:zerorecursion}
x^\star=\sum_{i=1}^m s_i v_i,\qquad s_1=c,\qquad
s_{i+1}=qh_\kappa(s_i),\qquad 1\le i<m.
\end{equation}
\item For every \(x\in C\), including boundary points,
\(\res_C(x)=\|F_V(x)\|\).
\end{enumerate}
\end{lemma}

\begin{proof}
Since \(\Pcal_R\) and \(h_\kappa\) are \(1\)-Lipschitz, orthonormality gives
\begin{align*}
\|T_V(x)-T_V(y)\|^2
&\le q^2\sum_{i=1}^{m-1}
|\langle v_i,\Pcal_Rx-\Pcal_Ry\rangle|^2\\
&\le q^2\|\Pcal_Rx-\Pcal_Ry\|^2
\le q^2\|x-y\|^2.
\end{align*}
If \(\|x\|\le R\), then \(\Pcal_Rx=x\), and therefore
\[
\|T_V(x)\|^2\le c^2+q^2\|x\|^2\le c^2+q^2R^2\le R^2,
\]
because \(c^2/R^2=1/(4m)\) and \(1-q^2=1/m-1/(4m^2)\ge1/(4m)\). This proves part~1.

For part~2,
\[
\|F_V(x)-F_V(y)\|\le\lambda(1+q)\|x-y\|\le L\|x-y\|,
\]
and
\[
\langle F_V(x)-F_V(y),x-y\rangle
\ge\lambda(1-q)\|x-y\|^2.
\]

Contraction gives a unique fixed point of \(T_V\). Since \(T_V\) maps into the frame span, the fixed point has the form \(\sum_i s_iv_i\). Substitution into \eqref{eq:operator} yields \eqref{eq:zerorecursion}. The coordinates are nonnegative and at most \(c\), so
\(\|x^\star\|^2\le mc^2=R^2/4\). Thus \(x^\star\) is in the interior of \(C\).

Finally, let \(x\in C\). In the interior, \(N_C(x)=\{0\}\). If \(\|x\|=R\), then \(N_C(x)=\{\alpha x:\alpha\ge0\}\), and
\[
\langle F_V(x),x\rangle
=\lambda(R^2-\langle T_V(x),x\rangle)\ge0
\]
because \(\|T_V(x)\|\le R\). Consequently,
\[
\|F_V(x)+\alpha x\|^2
=\|F_V(x)\|^2+2\alpha\langle F_V(x),x\rangle+\alpha^2R^2
\ge\|F_V(x)\|^2
\]
for every \(\alpha\ge0\). This proves part~4.
\end{proof}

The hard family therefore consists of globally defined, strongly monotone, \(L\)-Lipschitz operators on a fixed ball. Their strong-monotonicity parameter is \(\lambda(1-q)=L/(4m)\), which tends to zero as the horizon grows; no fixed positive strong-monotonicity constant is imposed on the problem class. The construction accommodates queries, outputs, and transcript computations outside the frame span and establishes the lower bound for the general monotone Lipschitz class.
\section{Accuracy certificates from one hidden coordinate}\label{sec:certificates}

The transcript argument will ensure that the final frame coordinate of the output is small. This section proves that such a condition alone controls both accuracy measures for every feasible output.

\subsection{Residual certificate}

The weighted telescoping argument in this subsection adapts the hidden-slab residual certificate of~\cite[Lemma~10.4]{zhangetal2026}; we record the adaptation explicitly because radial projection now permits queries outside the ball, while feasible outputs still satisfy \(\Pcal_Rx=x\).

\begin{lemma}[hidden-coordinate residual]\label{lem:hiddenres}
For every \(x\in C\) satisfying
\begin{equation}\label{eq:hiddencondition}
|\langle v_m,x\rangle|\le\kappa/2,
\end{equation}
we have
\begin{equation}\label{eq:hiddenres}
\res_C(x)=\|F_V(x)\|\ge\frac{\lambda R}{8m}=\frac{LD}{32m}.
\end{equation}
\end{lemma}

\begin{proof}
Write \(a_i=\langle v_i,x\rangle\) and \(e=x-T_V(x)\). Because \(x\in C\), \(\Pcal_Rx=x\), and the frame coordinates of \(e\) satisfy
\[
e_1=a_1-c,\qquad
e_i=a_i-qh_\kappa(a_{i-1})
\le a_i-qa_{i-1}+q\kappa
\quad(2\le i\le m),
\]
where Lemma~\ref{lem:gate} gives \(h_\kappa(a)\ge a-\kappa\) for nonnegative \(a\), and the odd extension gives the same inequality for all real \(a\).

Let \(w_i=q^{m-i}\). Since \(w_i>0\), multiplication and summation telescope:
\begin{align}
\sum_{i=1}^m w_i e_i
&\le a_m-cq^{m-1}+q\kappa\sum_{i=2}^m q^{m-i}\notag\\
&\le \frac\kappa2-\frac c2+m\kappa\notag\\
&\le \frac c{16}-\frac c2+\frac c8
\le-\frac c4.\label{eq:telescope}
\end{align}
Here \(q^{m-1}\ge1/2\), \(|a_m|\le\kappa/2\), \(m\kappa=c/8\), and \(\kappa/2\le c/16\). Since \(\|w\|^2=\sum_{i=1}^m q^{2(m-i)}\le m\),
\[
\|x-T_V(x)\|
\ge\frac{|\langle w,e\rangle|}{\|w\|}
\ge\frac{c}{4\sqrt m}=\frac{R}{8m}.
\]
Lemma~\ref{lem:regularity}(4), \(\lambda=L/2\), and \(D=2R\) complete the proof.
\end{proof}

The argument uses only one scalar coordinate of an otherwise arbitrary feasible output. It requires no coordinate-support or Krylov-span assumption, and it applies on the boundary, where for a general operator \(\res_C(x)\) need not equal \(\|F(x)\|\).

\subsection{Coordinates of the exact zero}

\begin{lemma}[coordinate bounds]\label{lem:zerocoordinates}
The coordinates \(s_i\) in \eqref{eq:zerorecursion} satisfy
\begin{equation}\label{eq:zerolower}
s_i\ge cq^{i-1}-q\kappa\sum_{j=0}^{i-2}q^j
\ge\frac{3c}{8},\qquad 1\le i\le m,
\end{equation}
with an empty sum when \(i=1\). In addition, \(0<s_i\le c\).
\end{lemma}

\begin{proof}
Since \(s_1=c\) and \(h_\kappa(s)\ge s-\kappa\), the recursion gives \(s_{i+1}\ge qs_i-q\kappa\). Induction yields the first inequality in \eqref{eq:zerolower}. Next, \(q^{i-1}\ge q^{m-1}\ge1/2\), while the geometric sum has at most \(m-1\) terms, each at most \(1\). Thus
\[
s_i\ge\frac c2-m\kappa=\frac{3c}{8}.
\]
Finally, \(0\le h_\kappa(s)\le s\) for \(s\ge0\), so \(s_{i+1}\le qs_i\le s_i\), and \(s_i\le c\). Strict positivity follows from the lower bound.
\end{proof}

\subsection{Minty-gap certificate}

The residual certificate does not directly prove a gap lower bound. For the latter, we construct a feasible dual point whose operator value is aligned with the hidden direction.

\begin{lemma}[hidden-coordinate Minty-gap certificate]\label{lem:hiddengap}
For every \(x\in C\) satisfying \eqref{eq:hiddencondition},
\begin{equation}\label{eq:hiddengap}
\gap_C(x)\ge\frac{\lambda c^2}{64}=\frac{LD^2}{2048m}.
\end{equation}
\end{lemma}

\begin{proof}
Write \(x_m=\langle v_m,x\rangle\), and define
\begin{equation}\label{eq:witness}
t=\frac{x_m+s_m}{2},\qquad y_t=x^\star+(t-s_m)v_m.
\end{equation}
Lemma~\ref{lem:zerocoordinates} gives \(s_m\ge3c/8>\kappa/2\). Together with \(|x_m|\le\kappa/2\), this implies \(0\le t\le s_m\). Hence \(y_t\) differs from \(x^\star\) only by reducing its last nonnegative coordinate, and
\(\|y_t\|\le\|x^\star\|\le R\). In particular, \(y_t\in C\) and \(\Pcal_Ry_t=y_t\).

For \(i<m\), the \(v_i\)-coordinate of \(y_t\) is \(s_i\). The coordinate recursion \eqref{eq:zerorecursion} therefore gives \(T_V(y_t)=x^\star\), and consequently
\begin{equation}\label{eq:witnessF}
F_V(y_t)=\lambda(y_t-x^\star)=\lambda(t-s_m)v_m.
\end{equation}
Evaluating the Minty-gap supremum at this feasible \(y_t\) yields
\begin{align}
\gap_C(x)
&\ge\langle F_V(y_t),x-y_t\rangle\notag\\
&=\lambda(t-s_m)(x_m-t)
=\frac\lambda4(x_m-s_m)^2.\label{eq:witnessidentity}
\end{align}
On the hidden-coordinate event,
\[
s_m-x_m\ge\frac{3c}{8}-\frac\kappa2
\ge\frac{3c}{8}-\frac c{16}\ge\frac c4.
\]
Substitution gives the first inequality in \eqref{eq:hiddengap}; \(\lambda=L/2\), \(c^2=R^2/(4m)\), and \(D=2R\) give the second.
\end{proof}

A fixed dual point would not yield this quadratic certificate. The witness in \eqref{eq:witness} depends on the output only through \(x_m\), and varies only the last coordinate of the exact hidden zero. This is what turns one unrevealed scalar into a uniform Minty-gap lower bound.
\section{Delayed transcript coupling and proof of the lower bound}\label{sec:coupling}

\subsection{Depth-truncated operators}

For \(0\le k\le m-1\), define
\begin{equation}\label{eq:truncated}
T^{(k)}(x)=cv_1+q\sum_{i=1}^{k}
 h_\kappa(\langle v_i,\Pcal_Rx\rangle)v_{i+1},
\qquad F^{(k)}(x)=\lambda(x-T^{(k)}(x)),
\end{equation}
with an empty sum when \(k=0\). Thus \(F^{(m-1)}=F_V\). Notice that \(F^{(k)}\) can use directions through \(v_{k+1}\), although its last gate input uses \(v_k\). This convention is important for the measurability argument.

Given \(N\) and \(\tau\), define deterministic integers
\begin{equation}\label{eq:depth}
k_r=0\quad(r\le\tau),\qquad
k_r=\max\{k_{r-1},k_{r-\tau}+1\}\quad(r>\tau).
\end{equation}

\begin{lemma}[delay-depth bound]\label{lem:depth}
For every \(r\ge1\),
\begin{equation}\label{eq:kbound}
k_r\le1+\left\lfloor\frac{r-1}{\tau}\right\rfloor.
\end{equation}
\end{lemma}

\begin{proof}
The bound is immediate for \(r\le\tau\). For \(r>\tau\), induction gives
\[
k_{r-1}\le1+\left\lfloor\frac{r-2}{\tau}\right\rfloor
\le1+\left\lfloor\frac{r-1}{\tau}\right\rfloor
\]
and
\[
k_{r-\tau}+1
\le2+\left\lfloor\frac{r-\tau-1}{\tau}\right\rfloor
=1+\left\lfloor\frac{r-1}{\tau}\right\rfloor.
\]
Taking the maximum proves \eqref{eq:kbound}.
\end{proof}

Fix an algorithm and its random seed. Simulate its run by returning \(F^{(k_s)}(q_s)\) to each real query issued in round \(s\), with the same response delay; dummy rounds return nothing and enter no history, with the notational padding \(q_r=0\) used only to define \(u_r\). For uniform notation below, \(q_r\) denotes the query rule evaluated on the current history, whether or not round \(r\) is designated as a real-query round. Denote the final simulated output by \(\widehat x^{\mathrm{sim}}\). The first query rule is independent of \(V\). If received histories agree, the next simulated query or idling decision agrees as well.

\begin{lemma}[simulated measurability]\label{lem:measurability}
On the simulated path, every response received by round \(r\) depends only on \(v_1,\ldots,v_{k_r}\). Consequently, \(q_r\) and \(u_r=\Pcal_Rq_r\) have the same property, and \(\widehat x^{\mathrm{sim}}\) depends only on directions through \(k_N\).
\end{lemma}

\begin{proof}
A response received by round \(r\) was issued in some round \(s\le r-\tau\). Its operator \(F^{(k_s)}\) uses directions through \(k_s+1\), and
\[
k_s+1\le k_{r-\tau}+1\le k_r.
\]
Thus all received responses have the stated measurability. The query is a deterministic function of these responses and the fixed seed, and the same applies to the final output at round \(N\).
\end{proof}

\subsection{Uniform frames and the flat-gate event}

A uniformly random frame is generated by taking the first \(m\) columns of a Haar-distributed orthogonal \(d\times d\) matrix. Conditional on any initial subset of columns, every remaining column is uniform on the unit sphere of the orthogonal complement.

Define
\begin{equation}\label{eq:Mandm}
M=1+\left\lfloor\frac{N-1}{\tau}\right\rfloor,
\qquad m=M+1,
\end{equation}
and choose
\begin{equation}\label{eq:dimension}
d\ge m+8192m^3\log\bigl(6(Nm+1)\bigr).
\end{equation}
By \eqref{eq:kbound}, \(k_N\le M=m-1\), so the final direction \(v_m\) is never used by the received simulated transcript.

Let \(E\) be the event that
\begin{equation}\label{eq:event}
|\langle v_i,u_r\rangle|\le\kappa/2
\quad\text{for every }1\le r\le N,\ k_r+1\le i\le m-1,
\end{equation}
and, simultaneously, \(|\langle v_m,\widehat x^{\mathrm{sim}}\rangle|\le\kappa/2\). These are precisely the gates omitted from each simulated response, together with the final hidden coordinate of the simulated output.

\begin{lemma}[random-frame concentration]\label{lem:concentration}
For every fixed algorithm seed, \(\Pr(E)\ge1/2\).
\end{lemma}

\begin{proof}
Condition on \(v_1,\ldots,v_{k_r}\). By Lemma~\ref{lem:measurability}, the simulated \(u_r\) is then fixed, and \(\|u_r\|\le R\). Each \(v_i\) with \(i\ge k_r+1\) is marginally uniform on the unit sphere of the remaining orthogonal complement, whose dimension is at least \(d-M\). Lemma~\ref{lem:sphere} with \(t=\kappa/2\) gives
\begin{equation}\label{eq:spherebound}
\Pr\bigl(|\langle v_i,u_r\rangle|>\kappa/2\bigr)
\le3\exp\!\left(-\frac{(d-M)\kappa^2}{32R^2}\right)
\le3\exp\!\left(-\frac{d-M}{8192m^3}\right),
\end{equation}
because \(\kappa^2/R^2=1/(256m^3)\). The same bound applies to \(\langle v_m,\widehat x^{\mathrm{sim}}\rangle\) after conditioning on \(v_1,\ldots,v_{k_N}\), since \(\widehat x^{\mathrm{sim}}\) is then fixed and \(\|\widehat x^{\mathrm{sim}}\|\le R\) by feasibility.

There are at most \(N(m-1)+1\le Nm\) events in the union. By \eqref{eq:dimension}, the right side of \eqref{eq:spherebound} is at most \(1/[2(Nm+1)]\). The union bound therefore gives
\[
\Pr(E^c)\le\frac{Nm}{2(Nm+1)}<\frac12.
\]
No conditioning on earlier success events is used.
\end{proof}

\subsection{Exact coupling on the good event}

\begin{lemma}[actual and simulated transcripts coincide]\label{lem:exactcoupling}
On \(E\), the actual run on \(F_V\) and the depth-truncated simulated run have identical queries and responses, and their final outputs satisfy \(\widehat x=\widehat x^{\mathrm{sim}}\). Moreover, the common output satisfies
\begin{equation}\label{eq:eventcertificates}
\res_C(\widehat x)\ge\frac{LD}{32m},
\qquad
\gap_C(\widehat x)\ge\frac{LD^2}{2048m}.
\end{equation}
\end{lemma}

\begin{proof}
Assume inductively that the received histories agree. Then the next real-query or idling decision agrees, as does \(q_r\) when a real query is issued. Dummy rounds have identical empty responses. At a real query, \eqref{eq:operator} and \eqref{eq:truncated} show that the actual and simulated responses differ only by
\[
F_V(q_r)-F^{(k_r)}(q_r)
=-\lambda q\sum_{i=k_r+1}^{m-1}
 h_\kappa(\langle v_i,u_r\rangle)v_{i+1}.
\]
Every scalar argument in this sum lies in \([-\kappa/2,\kappa/2]\) on \(E\). Exact flatness \eqref{eq:flat} makes every omitted gate zero, so the responses agree. Delay preserves equality of all later received histories, and the outputs also agree. On \(E\), the common output satisfies Lemmas~\ref{lem:hiddenres} and~\ref{lem:hiddengap}, which give \eqref{eq:eventcertificates}.
\end{proof}

The coupling is exact rather than approximate: on \(E\), there is no response discrepancy to accumulate over the horizon. This is also why the argument permits blind queries and arbitrary outside-domain probes without adding a query-norm assumption.

\subsection{General adaptive lower bound}

\begin{theorem}[general adaptive delayed lower bounds]\label{thm:mainlower}
For every \(N,\tau\ge1\) and \(L,D>0\), there are a finite dimension \(d\), a ball \(C\subset\R^d\) of diameter \(D\), and a distribution of monotone \(L\)-Lipschitz operators \(F:\R^d\to\R^d\), all independent of the algorithm, such that every algorithm in \(\Dcal_\tau\) satisfies
\begin{equation}\label{eq:mainlower}
\E[\res_C(\widehat x)]
\ge\frac{\tau LD}{64(N+2\tau)},
\qquad
\E[\gap_C(\widehat x)]
\ge\frac{\tau LD^2}{4096(N+2\tau)}.
\end{equation}
Both expectations are over the instance and the algorithm seed. No span, coordinate, zero-respecting, or query-update restriction is imposed; queries may be blind and may lie anywhere in the ambient space.
\end{theorem}

\begin{proof}
Use the distribution induced by a uniform frame \(V\) in the family \eqref{eq:parameters}--\eqref{eq:operator}, with \(m\) and \(d\) chosen by \eqref{eq:Mandm} and \eqref{eq:dimension}. Fix an algorithm and its seed. Lemmas~\ref{lem:concentration} and~\ref{lem:exactcoupling} give, with probability at least \(1/2\) over \(V\),
\[
\res_C(\widehat x)\ge\frac{LD}{32m},
\qquad
\gap_C(\widehat x)\ge\frac{LD^2}{2048m}.
\]
Integrating over the seed and \(V\) gives
\[
\E[\res_C(\widehat x)]\ge\frac{LD}{64m},
\qquad
\E[\gap_C(\widehat x)]\ge\frac{LD^2}{4096m}.
\]
Finally,
\[
m=M+1=2+\left\lfloor\frac{N-1}{\tau}\right\rfloor
\le\frac{N+2\tau}{\tau},
\]
so \(1/m\ge\tau/(N+2\tau)\), proving \eqref{eq:mainlower}. For either criterion, averaging over \(V\) also implies that every fixed algorithm has a fixed frame for which the expectation over its seed satisfies that criterion's bound.
\end{proof}

Combining Theorem~\ref{thm:mainlower} with Theorems~\ref{thm:delayedeg} and~\ref{thm:delayedfeg} completes Theorem~\ref{thm:headline}. Corollary~\ref{cor:nonidling} shows that the same optimal orders remain attainable without idling.
\section{Numerical experiments}\label{sec:numerical}

The experiments serve only as implementation and schedule verification: they quantify the inverse-iteration behavior of the two established base methods, illustrate the effect of delay at a fixed round horizon, and execute the spaced and non-idling schedules in a genuine delayed-oracle simulator. They do not test arbitrary adaptive competitors and are not independent evidence for the minimax lower bound. Exact error evaluation and per-seed records connect every displayed observation directly to the theoretical bounds.

\subsection{Test instances and exact accuracy evaluation}

All instances have \(R=1\), \(D=2\), \(L=1\), and initial point \(0\). We use five deterministic seeds, \(101,202,303,404,505\), for each instance class.

\paragraph{Affine skew operators.} In dimension \(d=20\), let \(J=\left(\begin{smallmatrix}0&-1\\1&0\end{smallmatrix}\right)\), and let \(S_0\) have diagonal blocks \(\theta_jJ\), where \(\theta_1,\ldots,\theta_{10}\) increase linearly from \(0.35\) to \(1\). For each seed \(s\), NumPy's \texttt{default\_rng(s)} generates a \(20\times20\) standard Gaussian matrix; its reduced QR factorization, without column-sign postprocessing, supplies \(Q\), and \(S=QS_0Q^\top\). The same generator then supplies a standard Gaussian vector \(z\), and \(z^*=z/(4\|z\|)\). Set
\[
F(x)=a+Sx,\qquad a=-Sz^*,\qquad C=B_2^{20}(1).
\]
Then \(F\) is monotone and \(1\)-Lipschitz, and \(z^*\) is its zero. Since \(\langle Sy,y\rangle=0\), the Minty gap has the exact expression
\begin{equation}\label{eq:affinegapnumerical}
\gap_C(x)
=\sup_{\|y\|\le1}\bigl(\langle a,x-y\rangle+\langle Sy,x\rangle\bigr)
=\langle a,x\rangle+\|S^\top x-a\|.
\end{equation}
No numerical maximization over \(C\) is required.

\paragraph{Nonlinear gated operators.} We also instantiate \eqref{eq:parameters}--\eqref{eq:operator} with \(m=8\), \(d=24\), and \(R=L=1\). For each seed, a fresh \texttt{default\_rng(s)} generates a \(24\times8\) standard Gaussian matrix, whose reduced QR factorization, again without column-sign postprocessing, supplies the orthonormal frame. These instances are globally strongly monotone and \(1\)-Lipschitz. For this class we evaluate the normal-cone residual; the affine gap formula \eqref{eq:affinegapnumerical} does not apply.

For either class, the ball residual is also evaluated exactly. If \(\|x\|<R\), then \(\res_C(x)=\|F(x)\|\). If \(\|x\|=R\), then \(N_C(x)=\{\alpha x:\alpha\ge0\}\), and minimizing \(\|F(x)+\alpha x\|^2\) over \(\alpha\ge0\) gives
\begin{equation}\label{eq:ballresnumerical}
\res_C(x)=
\begin{cases}
\|F(x)\|,&\langle F(x),x\rangle\ge0,\\[0.3em]
\sqrt{\|F(x)\|^2-\langle F(x),x\rangle^2/R^2},
&\langle F(x),x\rangle<0.
\end{cases}
\end{equation}
This boundary case is essential: replacing the residual by \(\|F(x)\|\) would not be valid for a general boundary iterate.

\subsection{Delayed-oracle protocol}

The simulator advances rounds \(1,\ldots,N\) and stores each response until its arrival round \(s+\tau\). A lane can update only after its pending response arrives. The spaced schedule is active in rounds \(1+j\tau\). The non-idling schedule executes \(\tau\) independent lane states, issues one real query in every round, and uses duplicate queries after a lane has terminated. All runs use \(\eta=1\). The implementation executes these queues and lane updates directly rather than inferring delayed behavior from synchronous iterates.

For the delay-scaling experiment, we fix \(N=4097\) and
\(\tau\in\{1,2,4,8,16,32,64\}\). Thus
\[
n_N=\left\lfloor\frac{4096}{2\tau}\right\rfloor
\in\{2048,1024,512,256,128,64,32\}.
\]
At every setting we run delayed extragradient and delayed composite-FEG on both instance classes. This gives \(70\) instance--class--delay records, each storing the errors from the applicable base methods. A second experiment fixes \(\tau=8\) and records iteration histories for \(n\in\{1,2,4,\ldots,256\}\), with \(N=16n+1\), giving \(90\) instance--iteration records. Shaded regions in the figures are ranges over the five generated instances, not statistical confidence intervals.

\subsection{Results}

\begin{table}[htbp]
\centering
\caption{Mean exact errors over five instances at fixed horizon \(N=4097\). The column \(2n_N\) counts spaced-schedule queries. Because \(n_N\) is halved when \(\tau\) is doubled, the error columns also display fixed-horizon delay scaling.}
\label{tab:delayresults}
\small
\begin{tabular}{@{}rrrrrr@{}}
\toprule
\(\tau\) & \(n_N\) & \(2n_N\) & {Affine gap} & {Affine residual} & {Gated residual}\\
\midrule
1 & 2048 & 4096 & \(8.7785\times10^{-5}\) & \(1.1479\times10^{-4}\) & \(1.9141\times10^{-4}\)\\
2 & 1024 & 2048 & \(1.7557\times10^{-4}\) & \(2.2959\times10^{-4}\) & \(3.8282\times10^{-4}\)\\
4 & 512 & 1024 & \(3.5114\times10^{-4}\) & \(4.5918\times10^{-4}\) & \(7.6565\times10^{-4}\)\\
8 & 256 & 512 & \(7.0228\times10^{-4}\) & \(9.1835\times10^{-4}\) & \(1.5313\times10^{-3}\)\\
16 & 128 & 256 & \(1.4045\times10^{-3}\) & \(1.8367\times10^{-3}\) & \(3.0626\times10^{-3}\)\\
32 & 64 & 128 & \(2.8042\times10^{-3}\) & \(3.6669\times10^{-3}\) & \(6.1252\times10^{-3}\)\\
64 & 32 & 64 & \(5.5444\times10^{-3}\) & \(7.2428\times10^{-3}\) & \(1.2180\times10^{-2}\)\\
\bottomrule
\end{tabular}
\end{table}

\begin{figure}[htbp]
\centering
\figinclude{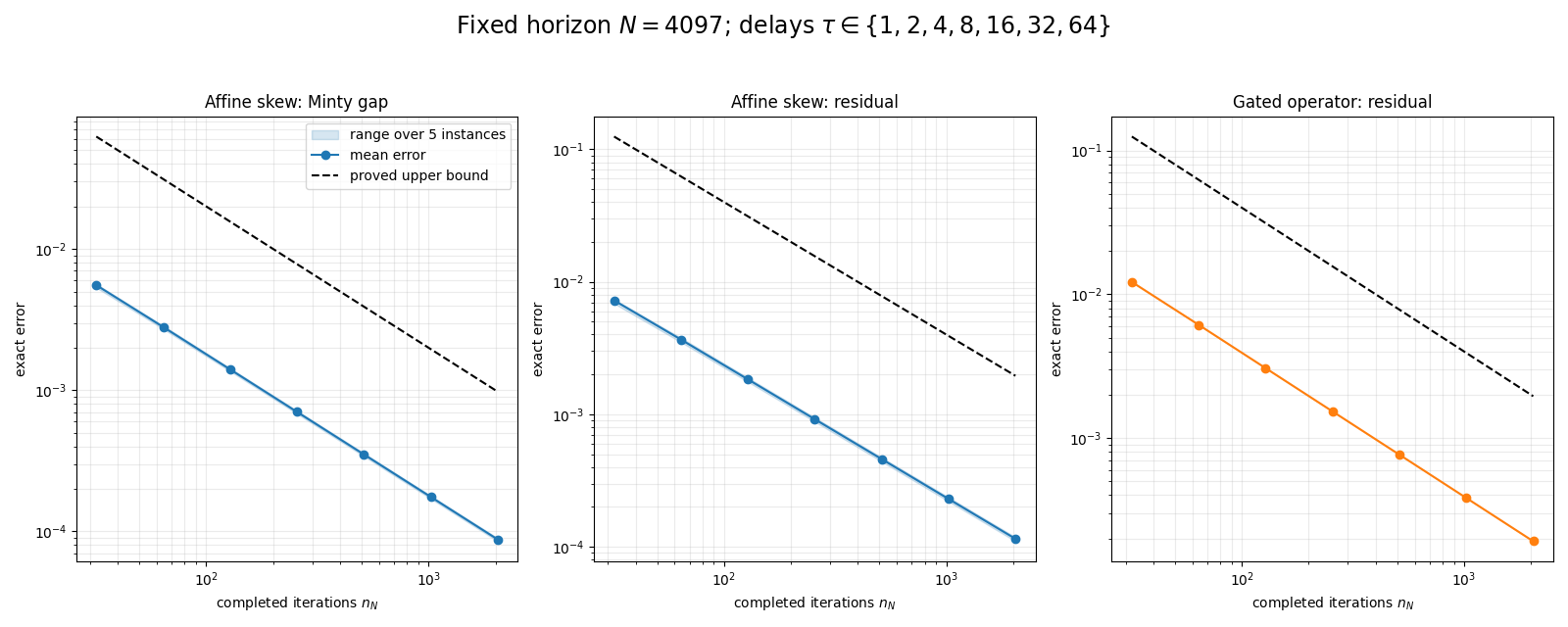}{width=\textwidth}
\caption{Fixed-horizon delay scaling for \(\tau\in\{1,2,4,8,16,32,64\}\). Points are means over five generated instances and shaded regions are instance ranges. Dashed lines are the diameter-correct upper bounds \(2/n_N\) (Minty gap) and \(4/n_N\) (residual).}
\label{fig:delayscaling}
\end{figure}

Table~\ref{tab:delayresults} shows nearly exact doubling of the mean errors as the delay doubles. Least-squares slopes of log mean error against \(\log n_N\) are \(\SlopeAffineGap\) for the affine Minty gap, \(\SlopeAffineResidual\) for the affine residual, and \(\SlopeGatedResidual\) for the gated residual. Figure~\ref{fig:delayscaling} compares the same observations with the proved bounds \(2/n_N\) for the gap and \(4/n_N\) for the residual. Every rounded mean error in Table~\ref{tab:delayresults} is below its corresponding bound; the largest mean error-to-bound ratios computed from the rounded entries are at most \(\MaxRoundedGapRatio\) for the gap and \(\MaxRoundedResidualRatio\) for the residual.

\begin{figure}[htbp]
\centering
\figinclude{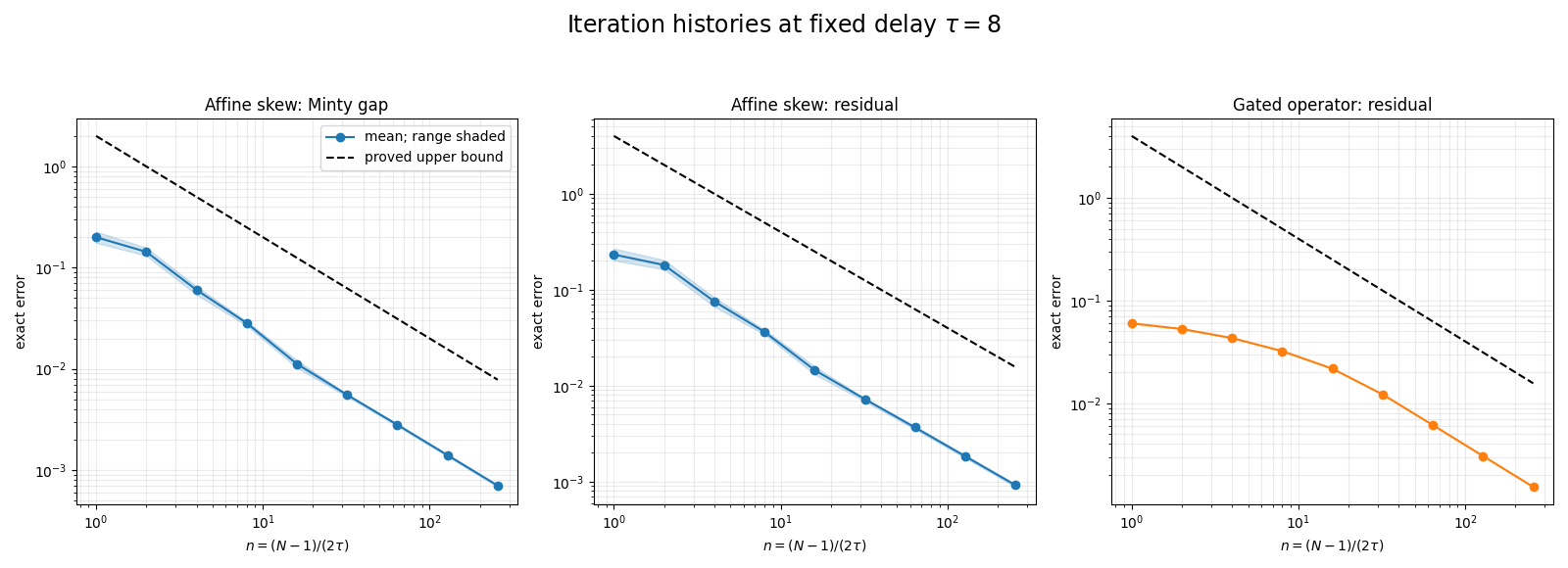}{width=\textwidth}
\caption{Iteration histories at fixed delay \(\tau=8\). The horizontal axis is the completed-iteration count \(n=(N-1)/(2\tau)\), so the displayed decay also represents inverse round complexity at fixed delay.}
\label{fig:iterationhistories}
\end{figure}

Figure~\ref{fig:iterationhistories} shows the same inverse-iteration behavior over the iteration histories. The early gated residual passes through a transient phase before entering its asymptotic inverse-iteration regime, while remaining below the proved worst-case bound.

The round-by-round implementation also checks the schedule identities. In all \(\ScheduleExactMatchCount\) of \(\ScheduleComparisonCount\) seed--delay--instance--method comparisons, the output of the spaced schedule and that of lane~1 in the non-idling schedule agree bitwise in floating-point arithmetic. At \(\tau=64\) and \(N=4097\), the spaced run completes \(32\) two-response iterations using \(64\) queries, whereas the non-idling run issues all \(4097\) real queries. Lane~1 issues \(65\) queries, receives \(64\) responses, and has one pending response at the horizon, exactly as in \eqref{eq:lanequeries}--\eqref{eq:laneiterations}.

The deterministic protocol, exact accuracy formulas, seeds, and parameter values above specify the experiments. The accompanying reproducibility supplement contains the complete \(70\) delay records, \(90\) history records, and \(105\) schedule comparisons, together with the environment specification, source and configuration hashes, a run manifest, and an independent replay report. Every table entry and figure in this section is generated from these per-seed records; independent replay reproduces the summary files, generated \LaTeX{} fragments, and figures byte for byte. These checks concern the displayed rates and delayed-schedule implementation, not the minimax lower bound.
\section{Discussion}\label{sec:discussion}

\subsection{Interpretation of the minimax theorem}

In the asymptotic regime \(N/\tau\to\infty\), a fixed response lag has a multiplicative effect on optimal round complexity. Because the lower bound permits every causal use of the received transcript, this factor characterizes the full adaptive policy class rather than a particular waiting rule, round-robin construction, or query-update mapping. The simulated depth cap advances by at most one level per round, and \(\tau\) rounds are required before a queried response can influence the transcript. Two sequential responses per virtual iteration suffice for the matching upper bounds, with both spaced and non-idling implementations.

The two accuracy criteria receive separate, order-optimal treatments: an ergodic output for the Minty gap and a last iterate for the residual, together with a direct hidden-coordinate residual certificate and a feasible output-dependent Minty witness. Exact flatness and radial projection cover blind and outside-domain queries. Computation and projection are uncharged in this information-complexity model, so the non-idling construction characterizes optimal oracle utilization and round complexity with full scheduling flexibility.

\subsection{Consequences for delayed algorithm design}

The tight rates provide an algorithm-independent benchmark for delayed VI methods: progress is governed by response-time information depth, and the optimal accuracy scales as \(\tau/N\) for both criteria. Spaced extragradient and composite-FEG attain this benchmark with deterministic two-response schedules, while the \(\tau\)-lane construction combines the same guarantees with full oracle occupancy. The explicit accuracy-to-round conversion also gives directly computable horizon requirements for a target expected accuracy.

Relative to nondelayed query-count lower bounds, the response-time recursion identifies the information available under delayed arrivals. Relative to fixed-delay span models and analyses of prescribed recursions, the theorem covers arbitrary randomized measurable transcript computation, including speculative and blind querying. The radially projected hard family accommodates unbounded ambient-space probes, and the unified hidden-coordinate certificates extend the residual obstruction to a direct restricted Minty-gap lower bound. These components together establish the multiplicative delay penalty as an optimal information-complexity phenomenon.

 \section*{Disclosure statement}

\subsection*{Ethical Approval and Consent to participate}
All authors have given their ethical approval and consent to participate in this article.
\subsection*{Consent for publication}
All authors gave consent for the publication of identifiable details in the journal and article.

\subsection*{Code availability} The complete numerical verification code, deterministic configuration, environment specification, run and replay reports, and SHA-256 manifests are included in the accompanying reproducibility supplement.

\subsection*{Availability of supporting data}
No external datasets were used. All synthetic per-seed simulation outputs underlying the tables and figures are included in the accompanying reproducibility supplement.
\subsection*{Competing interests}
The authors declare no competing interests.
\subsection*{Funding}
Not Applicable.

\section*{Declaration of AI assistance}
During the preparation of this work, the authors used an AI tool for LaTeX conversion, proof and consistency checking, reconstruction of numerical verification code, and editorial revision, and the authors reviewed and edited all resulting material and take full responsibility for the content of the manuscript.
\begingroup
\raggedright

\endgroup

\appendix
\section{A self-contained monotone composite-FEG estimate}\label{app:feg}

This appendix proves the synchronous estimate used in Theorem~\ref{thm:delayedfeg}. The iteration is the monotone specialization of composite-FEG introduced by Cai, Oikonomou, and Zheng~\cite{caioikonomouzheng}; the potential argument below is specialized to \(F+N_C\) and written out without using their general comonotonicity identities.

Let \(z_0\in C\), \(c_0=0\), and \(0<\eta\le1/L\). For \(k\ge0\), recall \eqref{eq:fega}--\eqref{eq:fegc}, with \(\beta_k=1/(k+1)\). Since \(c_k\in N_C(z_k)\), it is convenient to define
\begin{equation}\label{eq:ak}
a_k=\eta(F(z_k)+c_k),\qquad
U_k=\frac{k^2}{2}\|a_k\|^2+k\langle a_k,z_k-z_0\rangle
\quad(k\ge1).
\end{equation}

\begin{lemma}[initialization]\label{lem:feginitial}
The first potential satisfies
\begin{equation}\label{eq:feginitial}
U_1\le\frac{\eta^2L^2-1}{2}\|z_1-z_0\|^2\le0.
\end{equation}
\end{lemma}

\begin{proof}
At \(k=0\), \(\beta_0=1\), so \(z_{1/2}=z_0\), \(z_1=P_C(z_0-\eta F(z_0))\), and
\(\eta c_1=z_0-\eta F(z_0)-z_1\). Put \(d=z_1-z_0\) and \(g=\eta(F(z_1)-F(z_0))\). Then \(a_1=g-d\), and hence
\[
U_1=\frac12\|g-d\|^2+\langle g-d,d\rangle
=\frac12\|g\|^2-\frac12\|d\|^2.
\]
Lipschitz continuity gives \(\|g\|\le\eta L\|d\|\), proving \eqref{eq:feginitial}.
\end{proof}

\begin{lemma}[potential decrease]\label{lem:fegdecrease}
For every \(k\ge1\),
\begin{equation}\label{eq:fegdecrease}
U_{k+1}\le U_k-
\frac{(1-\eta^2L^2)(k+1)^2}{2}
\|z_{k+1}-z_{k+1/2}\|^2.
\end{equation}
\end{lemma}

\begin{proof}
Fix \(k\ge1\), and abbreviate
\[
a=a_k,\quad b=a_{k+1},\quad
x_1=z_k,\quad x_2=z_{k+1/2},\quad x_3=z_{k+1},
\]
\[
y_2=\eta F(x_2),\quad y_3=\eta F(x_3),\quad
d=x_3-x_1,\quad e=x_3-x_2,\quad f=y_2-y_3.
\]
The two update equations \eqref{eq:fega}--\eqref{eq:fegc} give
\begin{align}
x_0-x_1&=(k+1)(x_2-x_1)+ka,\label{eq:fegrel1}\\
b&=\frac{k}{k+1}a-f-e,\label{eq:fegrel2}
\end{align}
where \(x_0=z_0\). Indeed, \eqref{eq:fegrel1} is a rearrangement of \eqref{eq:fega}; for \eqref{eq:fegrel2}, use \(\eta c_{k+1}=x_1-y_2+(x_0-x_1)/(k+1)-x_3\) and \(b=y_3+\eta c_{k+1}\).

Substitution of \eqref{eq:fegrel1}--\eqref{eq:fegrel2} and \(d=e+x_2-x_1\) into the definition \eqref{eq:ak}, followed by expansion of the squared norms, yields the purely algebraic identity
\begin{equation}\label{eq:fegidentity}
U_k-U_{k+1}
=k(k+1)\langle b-a,d\rangle
+\frac{(k+1)^2}{2}\bigl(\|e\|^2-\|f\|^2\bigr).
\end{equation}
Because \(c_k\in N_C(z_k)\) and \(c_{k+1}\in N_C(z_{k+1})\), monotonicity of \(F+N_C\) gives
\[
\langle b-a,d\rangle
=\eta\langle F(z_{k+1})+c_{k+1}-F(z_k)-c_k,z_{k+1}-z_k\rangle
\ge0.
\]
Also, \(\|f\|=\eta\|F(z_{k+1/2})-F(z_{k+1})\|\le\eta L\|e\|\). Substitution into \eqref{eq:fegidentity} proves \eqref{eq:fegdecrease}.
\end{proof}

\begin{lemma}[potential lower bound]\label{lem:feglower}
Let \(z^*\in\SOL(F,C)\) and \(T\ge1\). Then
\begin{equation}\label{eq:feglower}
U_T\ge\frac{\eta^2T^2}{4}\res_C(z_T)^2-\|z_0-z^*\|^2.
\end{equation}
\end{lemma}

\begin{proof}
Choose \(c^*\in N_C(z^*)\) with \(F(z^*)+c^*=0\). Monotonicity of \(F\) and of \(N_C\) implies
\[
\langle F(z_T)+c_T,z_T-z^*\rangle
=\langle F(z_T)+c_T-F(z^*)-c^*,z_T-z^*\rangle\ge0.
\]
Therefore
\[
T\langle a_T,z_T-z_0\rangle
\ge T\langle a_T,z^*-z_0\rangle
\ge-\frac{T^2}{4}\|a_T\|^2-\|z_0-z^*\|^2,
\]
where the last step is Young's inequality. Since \(c_T\in N_C(z_T)\),
\(\|a_T\|=\eta\|F(z_T)+c_T\|\ge\eta\res_C(z_T)\). Combining these estimates with \eqref{eq:ak} proves \eqref{eq:feglower}.
\end{proof}

\begin{theorem}[last-iterate residual rate]\label{thm:fegbase}
For every \(T\ge1\), the iteration \eqref{eq:fega}--\eqref{eq:fegc} with \(0<\eta\le1/L\) satisfies
\begin{equation}\label{eq:fegbase}
\res_C(z_T)
\le\frac{2\,\dist(z_0,\SOL(F,C))}{\eta T}.
\end{equation}
\end{theorem}

\begin{proof}
Lemmas~\ref{lem:feginitial} and~\ref{lem:fegdecrease} imply \(U_T\le U_1\le0\). Lemma~\ref{lem:feglower}, with \(z^*\) chosen as a closest solution to \(z_0\), therefore gives
\[
\frac{\eta^2T^2}{4}\res_C(z_T)^2
\le\dist(z_0,\SOL(F,C))^2.
\]
Taking square roots proves \eqref{eq:fegbase}.
\end{proof}
\section{An elementary spherical-concentration estimate}\label{app:concentration}

The following bound is sufficient for Lemma~\ref{lem:concentration}. Its proof uses only Gaussian rotation invariance, a Gaussian tail estimate, and a moment-generating-function bound for the chi-squared distribution.

\begin{lemma}\label{lem:sphere}
Let \(v\) be uniform on the unit sphere in \(\R^n\), and let \(u\in\R^n\) satisfy \(\|u\|\le R\). For every \(0<t\le R\),
\begin{equation}\label{eq:sphereappendix}
\Pr\bigl(|\langle v,u\rangle|>t\bigr)
\le3\exp\!\left(-\frac{nt^2}{8R^2}\right).
\end{equation}
\end{lemma}

\begin{proof}
The claim is trivial when \(u=0\), so assume \(u\ne0\). Let \(g\sim N(0,I_n)\). Rotation invariance gives the distributional identity \(v\overset{d}=g/\|g\|\). If \(|\langle v,u\rangle|>t\), then either \(\|g\|<\sqrt n/2\), or \(\|g\|\ge\sqrt n/2\) and \(|\langle g,u\rangle|>t\sqrt n/2\). Thus
\begin{equation}\label{eq:sphereunion}
\Pr(|\langle v,u\rangle|>t)
\le\Pr(\|g\|^2<n/4)
+\Pr\bigl(|\langle g,u\rangle|>t\sqrt n/2\bigr).
\end{equation}

The random variable \(Z=\langle g,u\rangle\) is centered Gaussian with variance \(\|u\|^2\le R^2\). For every \(s>0\), the Gaussian moment-generating function and Markov's inequality give
\[
\Pr(Z>a)\le e^{-sa}\E[e^{sZ}]
\le\exp\!\left(-sa+\frac{s^2R^2}{2}\right).
\]
Optimizing at \(s=a/R^2\), and applying the same estimate to \(-Z\), yields
\[
\Pr(|Z|>a)\le2e^{-a^2/(2R^2)}.
\]
With \(a=t\sqrt n/2\), the second term in \eqref{eq:sphereunion} is at most \(2e^{-nt^2/(8R^2)}\).

For the first term, Markov's inequality and independence of the Gaussian coordinates give
\begin{align*}
\Pr(\|g\|^2<n/4)
&=\Pr(e^{-\|g\|^2}>e^{-n/4})\\
&\le e^{n/4}\E[e^{-\|g\|^2}]
=e^{n/4}3^{-n/2}
\le e^{-n/4},
\end{align*}
where \(\E[e^{-g_i^2}]=3^{-1/2}\) and \(1/4-\tfrac12\log3<-1/4\). Finally, \(t\le R\) implies \(nt^2/(8R^2)\le n/8<n/4\), so \(e^{-n/4}\le e^{-nt^2/(8R^2)}\). Substitution into \eqref{eq:sphereunion} proves \eqref{eq:sphereappendix}.
\end{proof}

\end{document}